\documentclass[11pt]{article}
\usepackage{amsmath,amssymb,amsthm,indentfirst,authblk}
\usepackage{microtype}
\usepackage[hidelinks]{hyperref}
\hypersetup{pdftitle={Upper bounds for Steklov eigenvalues on the Heisenberg group},
            pdfauthor={Jun Sun and Xianjing Zheng}}
\newcommand{\address}[1]{\textbf{Address:} #1}
\newcommand{\email}[1]{\textbf{E-mail:} \texttt{#1}}
\numberwithin{equation}{section}
\newtheorem{theorem}{Theorem}[section]
\newtheorem{lem}[theorem]{Lemma}
\newtheorem{cor}[theorem]{Corollary}
\theoremstyle{remark}

\newtheorem{example}[theorem]{Example}

\title{Upper bounds for Steklov eigenvalues on the Heisenberg group}
\author{Jun Sun\thanks{\address{School of Mathematics and Statistics, Wuhan University, Wuhan, Hubei Province, China}; \email{sunjun@whu.edu.cn}} 
        \and 
        Xianjing Zheng\thanks{\address{School of Mathematics and Statistics, Wuhan University, Wuhan, Hubei Province, China}; \email{xianjingzheng@whu.edu.cn}}}
\date{}

\begin{document}
	\maketitle
   \noindent {\bfseries Abstract}\quad
Geometric estimates for Steklov eigenvalues have been
extensively studied on Riemannian manifolds.
As a first step toward extending these estimates to strictly
pseudoconvex CR manifolds, we study the horizontal Steklov
problem for the sub-Laplacian on the Heisenberg group
$\mathbb H^n$. For bounded connected domains with Euclidean
$C^2$ boundary, we prove that the spectrum is discrete and
derive an isoperimetric-type upper bound for each positive
eigenvalue. Moreover, we obtain a further explicit bound
for the first $2n$ positive eigenvalues. Finally, we establish
a volume-dependent upper bound of order $k^{\frac{1}{Q-1}}$ for
the $k$th positive eigenvalue, where $Q=2n+2$ is the
homogeneous dimension. By deriving a matching lower bound
for each fixed domain, we show that the exponent $\frac{1}{Q-1}$
is optimal.


    \vspace{0.3cm}

\section{Introduction}
Let $\Omega$ be a relatively compact connected domain
with smooth nonempty boundary in a Riemannian
manifold $(M,g)$ of dimension $d\geq2$.
For $f\in C^\infty(\partial\Omega)$, let $u_f$ denote
its harmonic extension to $\Omega$.
The Dirichlet-to-Neumann operator is given by
\[
  \mathcal Df=\partial_\nu u_f,
\]
where $\nu$ is the outward unit normal.
Its spectrum consists of a sequence of eigenvalues
\[
  0=\sigma_0<\sigma_1\leq\sigma_2\leq\cdots
  \longrightarrow\infty,
\]
counted with multiplicity.
The corresponding eigenfunctions form an orthonormal
basis of $L^2(\partial\Omega)$, and their harmonic
extensions satisfy the Steklov eigenvalue problem
(see \cite[Section~1]{CGGS})
\begin{align}\label{sp in rm}
    \begin{cases}
    \Delta u_k = 0              & \text{in } \Omega, \\[2pt]
    \partial_\nu u_k = \sigma_k u_k & \text{on } \partial \Omega.
\end{cases}
\end{align}

The functions $u_k$ are referred to as the \emph{Steklov eigenfunctions}
of $\Omega$, while the sequence of eigenvalues $(\sigma_k)_{k \geq 0}$
is the \emph{Steklov spectrum} of $\Omega$.

The geometric study of Steklov eigenvalues can be traced back to
Weinstock~\cite{Weinstock}, who proved in 1954 that every bounded simply connected planar domain $\Omega$ with smooth boundary satisfies 
\begin{equation*}
    \sigma_1(\Omega)|\partial\Omega|\leq 2\pi,
\end{equation*}
 with equality if and only if $\Omega$ is a disk. Hersch, Payne, and Schiffer~\cite{HPS1974} extended this inequality to higher eigenvalues by showing that
\[
  \sigma_k(\Omega)|\partial\Omega|\leq 2\pi k,
  \qquad k\geq 1.
\]
Girouard and Polterovich~\cite{GP2010} proved that this bound is sharp for every $k$. For $k\geq 2$, it is approached by simply connected domains degenerating to a disjoint union of $k$ identical disks.

 Under a volume constraint, Brock~\cite{Brock} obtained a sharp
inequality involving the first $n$ positive Steklov eigenvalues.
Let $\Omega\subset\mathbb R^n$, $n\geq 2$, be a bounded domain with
smooth boundary, and let $\Omega^\ast$ be a ball of the same volume.
Then
\[
  \sum_{j=1}^{n}\frac{1}{\sigma_j(\Omega)}
  \geq \frac{n}{\sigma_1(\Omega^\ast)}.
\]
In particular, $\sigma_1(\Omega)\leq\sigma_1(\Omega^\ast)$, with
equality if and only if $\Omega$ is a ball.

In 2011, Colbois, El Soufi, and Girouard~\cite{CESG}
proved that, for every bounded smooth domain
$\Omega\subset\mathbb R^n$, the $k$-th positive Steklov
eigenvalue satisfies
\begin{equation}\label{eq:intro-cesg}
  \sigma_k(\Omega)
  \leq \frac{C_n\,k^{2/n}|\Omega|^{(n-2)/n}}{|\partial \Omega|},
  \qquad k\geq1,
\end{equation}
where \(C_n\) depends only on \(n\).

For the first $n$ positive eigenvalues of a bounded smooth domain
$\Omega\subset\mathbb R^n$, Shi and Yu~\cite{ShiYu2016} proved the
trace estimate
\[
  \sum_{j=1}^{n}\sigma_j(\Omega)
  \leq \frac{|\partial\Omega|}{|\Omega|}.
\]
Since $(n-k+1)\sigma_k(\Omega)\leq\sum_{j=k}^{n}\sigma_j(\Omega)$,
this yields the individual bounds
\[
  \sigma_k(\Omega)
  \leq \frac{|\partial\Omega|}{(n-k+1)|\Omega|},
  \qquad 1\leq k\leq n,
\]
also obtained by Yang and Yu~\cite{YangYu}.

For a fixed bounded smooth domain $\Omega\subset\mathbb R^n$,
Weyl's law (see, e.g., \cite[Section~2.2]{CGGS})
implies that the Steklov eigenvalues grow at the rate
$k^{1/(n-1)}$ as $k\to\infty$. A natural question
is whether one can obtain a universal upper bound with
the same growth rate in $k$.

Recently, Provenzano~\cite{Provenzano2026}
proved that, for $n\geq3$, there exists no constant $C_n>0$
depending only on $n$ such that
\[
  \sigma_k(\Omega)
  \leq C_n
  \left(\frac{k}{|\partial\Omega|}\right)^{\frac{1}{n-1}}
\]
for every bounded smooth domain $\Omega\subset\mathbb R^n$
and every integer $k\geq1$.
On the other hand, under volume normalization,
Provenzano~\cite{Provenzano2026} established
the following upper bound
\begin{equation}\label{eq:intro-provenzano}
  \sigma_k(\Omega)
  \leq C_n\frac{k^{1/(n-1)}}{|\Omega|^{1/n}},
  \qquad k\geq1,
\end{equation}
where $C_n>0$ depends only on $n$.
In view of Weyl's law, the exponent $1/(n-1)$ of $k$
in \eqref{eq:intro-provenzano} is optimal.
For a comprehensive survey of recent developments in
the Steklov eigenvalue problem, we refer the reader to
Colbois, Girouard, Gordon, and Sher~\cite{CGGS}.

In this paper, we establish three upper bounds for horizontal Steklov eigenvalues on the Heisenberg group $\mathbb H^n$. The first is an analogue of $(\ref{eq:intro-cesg})$, in which the homogeneous dimension $Q=2n+2$ governs the exponents of $k$ and $|\Omega|$. For the second estimate, by using test functions constructed from the horizontal coordinates, we obtain a horizontal analogue of the Euclidean sum estimate of Shi and Yu~\cite{ShiYu2016} for the first $2n$ positive Steklov eigenvalues. As a consequence, we obtain individual bounds analogous to those of Yang and Yu~\cite{YangYu}. Finally, motivated by the recent result of Provenzano~\cite{Provenzano2026}, we establish a horizontal analogue of \eqref{eq:intro-provenzano}. An important feature of this estimate is the optimality of the exponent $1/(Q-1)$ of $k$.

Let $n\geq 1$. We equip the Heisenberg group $\mathbb H^n$ with its standard CR structure. For $p=(x,y,t)$ and $q=(x',y',t')$, the group law is
given by
\[
  pq=(x+x',y+y',
  t+t'+2(y\cdot x'-x\cdot y')).
\]
The associated family of nonisotropic dilations is
given by
\[
  \delta_r(x,y,t)=(rx,ry,r^2t),
  \qquad r>0.
\]In coordinates $(x,y,t)$, the horizontal bundle $H$ is spanned by the vector fields
\[
  X_j=\partial_{x_j}+2y_j\partial_t,\qquad
  Y_j=\partial_{y_j}-2x_j\partial_t,\qquad 1\leq j\leq n.
\]
The horizontal inner product $\langle\cdot,\cdot\rangle_H$ is
determined by declaring these fields to be orthonormal. We denote by $d_{CC}$ the induced Carnot--Carath\'eodory distance, by $dV$ the Lebesgue measure, and by $Q=2n+2$ the homogeneous dimension.
For a smooth function $u$, the horizontal gradient and the
sub-Laplacian are given by
\[
  \nabla^H u
  =\sum_{j=1}^n\bigl((X_j u)X_j+(Y_j u)Y_j\bigr),
  \qquad
  \Delta_b u
  =\sum_{j=1}^n\bigl(X_j^2u+Y_j^2u\bigr).
\]

Let $\Omega\subset\mathbb H^n$ be a nonempty bounded connected
domain with Euclidean $C^2$ boundary $\partial\Omega$.
Let $\nu_E$ and $dS_E$ denote the Euclidean outward unit normal and surface measure on $\partial\Omega$, respectively. Using the Euclidean inner product $\langle\cdot,\cdot\rangle_E$, define the
unnormalized outward horizontal normal by
\[
  N_H
  =\sum_{j=1}^n
    \bigl(\langle X_j,\nu_E\rangle_E X_j
         +\langle Y_j,\nu_E\rangle_E Y_j\bigr).
\]
A point $p\in \partial\Omega$ is called characteristic if $H_p\subset T_p(\partial\Omega)$,
or equivalently if $N_H(p)=0$. We denote the characteristic set by
\[
  \Sigma=\{p\in \partial\Omega:N_H(p)=0\}.
\]
On $\partial\Omega\setminus\Sigma$, the outward horizontal unit normal is $\nu_H=\frac{N_H}{|N_H|_H}$. The horizontal perimeter measure on $\partial\Omega$ is
\[
  d\mu=dP_H=|N_H|_H\,dS_E,
\]
so that $\mu(\Sigma)=\int_{\Sigma}d\mu=0$. For the corresponding Neumann boundary condition
for the sub-Laplacian on strictly pseudoconvex
CR manifolds, see Kokarev~\cite{Kokarev2013}.

For $u,v\in W_H^{1,2}(\Omega)$, define the horizontal energy form by
\[
  a(u,v)
  =\int_\Omega\langle\nabla^Hu,\nabla^Hv\rangle_H\,dV
  =\sum_{j=1}^n\int_\Omega
    \bigl((X_ju)(X_jv)+(Y_ju)(Y_jv)\bigr)\,dV,
\]
where the horizontal derivatives are understood in the weak sense. We equip $W_H^{1,2}(\Omega)$ with the norm
\[
  \|u\|_{W_H^{1,2}(\Omega)}^{2}=\|u\|_{L^2(\Omega)}^2+a(u,u).
\]
Let $T:W_H^{1,2}(\Omega)\to L^2(\partial\Omega,\mu)$ be the trace operator constructed in Section \ref{sec:steklov-spectrum-proof}. We call a real number $\sigma$ is a weak horizontal Steklov eigenvalue if there exists $u\in W_H^{1,2}(\Omega)\setminus\{0\}$ such that
\begin{equation}
\label{eq:weak-horizontal-steklov}
  a(u,v)=\sigma\int_{\partial\Omega}(Tu)(Tv)\,dP_H
  \qquad\text{for every }v\in W_H^{1,2}(\Omega).
\end{equation}
For $u\in W_H^{1,2}(\Omega)$ with $Tu\neq 0$, the associated Rayleigh quotient is
\[
  \mathcal R_\Omega(u)=  \frac{\displaystyle\int_\Omega|\nabla^Hu|^2_H\,dV}{\displaystyle\int_{\partial\Omega}|Tu|^2\,dP_H}
  =\frac{a(u,u)}{\displaystyle\int_{\partial\Omega}|Tu|^2\,dP_H}.
\]
For $f,g\in L^2(\partial\Omega,\mu)$, we write $\Lambda_H f=g$ if there exists $u\in W_H^{1,2}$
with $Tu=f$ such that
\[
  a(u,v)=\int_{\partial\Omega} g\,Tv\,dP_H \qquad\text{for every }v\in W_H^{1,2}.
\]

Testing \eqref{eq:weak-horizontal-steklov} with functions in
$C_c^\infty(\Omega)$ gives $\Delta_b u=0$ in $\Omega$ in the
sense of distributions. For a sufficiently smooth eigenfunction,
Green's formula yields the pointwise boundary condition
\[
  \langle\nabla^Hu,\nu_H\rangle_H=\sigma u
  \qquad\text{on }\partial\Omega\setminus\Sigma.
\]
The weak identity is formulated on all of $\partial\Omega$ with respect to $dP_H$ and requires no pointwise boundary condition on $\Sigma$.
We now state our results for the horizontal Steklov spectrum
of $\Omega$.

First we establish the discreteness of the horizontal Steklov spectrum and give two variational characterizations of its eigenvalues.

\begin{theorem}
\label{thm:horizontal-steklov-spectrum}
Let $\Omega\subset\mathbb H^n$ be a nonempty bounded connected domain with Euclidean $C^2$ boundary. The weak horizontal Dirichlet-to-Neumann operator $\Lambda_H$ in
$L^2(\partial\Omega,dP_H)$ is nonnegative and self-adjoint and has compact resolvent. Its eigenvalues are precisely the eigenvalues of \eqref{eq:weak-horizontal-steklov}. Counted with multiplicity, they form a sequence
\begin{equation}\label{eq:horizontal-steklov-spectrum}
  0=\sigma_0^H(\Omega)<\sigma_1^H(\Omega)
  \leq\sigma_2^H(\Omega)\leq\cdots \to \infty.
\end{equation}
Each eigenvalue has finite multiplicity, and the zero eigenspace consists of the constants. The eigenfunctions $u_j$ can be chosen so that $\psi_j=Tu_j$, $j\geq0$, form an orthonormal basis of $L^2(\partial\Omega,dP_H)$.

Moreover, for every $k\geq0$,
\begin{align}
  \sigma_k^H(\Omega)
  &=\min_{\substack{u\in W_H^{1,2}(\Omega),\ Tu\ne0\\
       \int_{\partial\Omega}(Tu)\psi_j\,dP_H=0,\ 0\leq j<k}}
       \mathcal R_\Omega(u),
       \label{eq:spec-orthogonal-minimum}\\
  \sigma_k^H(\Omega)
  &=\min_{\substack{E\subset W_H^{1,2}(\Omega),\ \dim E=k+1\\
                    E\cap\ker T=\{0\}}}
       \ \max_{u\in E\setminus\{0\}}\mathcal R_\Omega(u).
       \label{eq:horizontal-steklov-minmax}
\end{align}
For $k=0$, the orthogonality conditions in
\eqref{eq:spec-orthogonal-minimum} are empty.
\end{theorem}

Combining the min--max characterization \eqref{eq:horizontal-steklov-minmax} with the annulus decomposition of Grigor'yan, Netrusov, and Yau, we obtain an upper bound for $\sigma_k^H(\Omega)$ valid for every $k\geq 1$.

\begin{theorem}
\label{thm:horizontal-steklov-annular}
There exists a constant $K_n>0$ depending only on $n$ such that, for every
integer $k\geq 1$,
\begin{equation}
\label{eq:horizontal-steklov-annular}
\sigma_k^H(\Omega) \leq \frac{K_n\,k^{2/Q}\,|\Omega|^{(Q-2)/Q}}{P_H(\Omega)},
\end{equation}
where $Q=2n+2$ and $P_H(\Omega)=\displaystyle \int_{\partial\Omega}dP_H$.
\end{theorem}

For the first $2n$ positive eigenvalues, we obtain another upper bound by using linear combinations of the $2n$ horizontal coordinate functions as trial functions in the variational characterization \eqref{eq:spec-orthogonal-minimum}.

\begin{theorem}
\label{thm:horizontal-steklov-coordinates}
Let $\Omega\subset\mathbb H^n$ be a nonempty bounded connected domain
with Euclidean $C^2$ boundary. The first $2n$ positive horizontal
Steklov eigenvalues satisfy
\begin{equation}\label{eq:horizontal-steklov-coordinate-sum}
  \sum_{j=1}^{2n}\sigma_j^H(\Omega)
  <  \frac{P_H(\Omega)}{|\Omega|}.
\end{equation}
In particular, for every $1\leq k\leq 2n$,
\begin{equation}\label{eq:horizontal-steklov-coordinate}
  \sigma_k^H(\Omega)
  <  \frac{P_H(\Omega)}{(2n-k+1)|\Omega|}.
\end{equation}
\end{theorem}

Combining the two estimates above immediately yields an upper bound for the first $2n$ positive horizontal Steklov eigenvalues which is independent of the horizontal perimeter $P_H(\Omega)$.

\begin{cor}
    The first $2n$ positive horizontal Steklov eigenvalues satisfy
\begin{equation}
\sigma_k^H(\Omega) <  \sqrt{\frac{K_n}{(2n-k+1)}}\bigl(\frac{k}{|\Omega|}\bigr)^{\frac{1}{Q}}, 
\end{equation}
for every integer $1\leq k\leq 2n$.
\end{cor}

The preceding estimate is restricted to the first
$2n$ positive eigenvalues. Our final result provides
a volume-dependent upper bound valid for every
$k\geq1$. Moreover, we show that the exponent of $k$
is optimal by establishing a matching lower bound
for each fixed domain.

\begin{theorem}\label{thm:isometric upper bound}
    There exists a constant $C_n>0$ depending only on $n$ such that, for every integer $k\geq 1$,
 \begin{equation}\label{eq:isometric upper bound}
     \sigma_k^H(\Omega)\leq \frac{C_{n}k^{\frac{1}{Q-1}}}{|\Omega|^{\frac{1}{Q}}},
 \end{equation}
where $Q=2n+2$. Moreover, for each fixed $\Omega$ there exists $c_\Omega>0$ such that
\begin{equation}\label{eq:horizontal-steklov-growth}
  \sigma_k^H(\Omega)\geq c_\Omega\,k^{\frac{1}{Q-1}}
  \qquad\text{for every integer } k\geq1.
\end{equation}
Thus the exponent of $k$ in \eqref{eq:isometric upper bound}
is optimal even for a fixed domain.
\end{theorem}

\section{Proof of Theorem \ref{thm:horizontal-steklov-spectrum}}\label{sec:steklov-spectrum-proof}
First we prove the compactness of the trace operator.
\begin{lem}
\label{lem:c2-compact-trace}
Under the geometric assumptions of
Theorem~\ref{thm:horizontal-steklov-spectrum}, restriction of ambient smooth functions to $S$ extends uniquely to a compact linear operator
\[
  T:W_H^{1,2}(\Omega)\longrightarrow L^2(\partial\Omega,dP_H).
\]
Its range is dense in $L^2(\partial\Omega,dP_H)$.
\end{lem}

\begin{proof}
Write $S=\partial\Omega$, $V=W_H^{1,2}(\Omega)$,
$B=L^2(S,\mu)$, and $d\mu=dP_H$.
Throughout this proof, we write $d=d_{CC}$ for the
Carnot--Carath\'eodory distance on $\mathbb H^n$.
For $p\in\mathbb H^n$ and $r>0$, let
\[
  B_{CC}(p,r)=\{q\in\mathbb H^n:d(p,q)<r\}.
\]
For $p\in S$, we denote the corresponding ball in
the metric subspace $(S,d)$ by
\[
  B_S(p,r)=S\cap B_{CC}(p,r).
\]

By Monti--Morbidelli~\cite[Theorem~1.3]{MM},
$\Omega$ is nontangentially accessible.
In particular, it is an $(\varepsilon,\delta)$-domain.
By Proposition~4.6 and Theorem~6.2 of
Danielli--Garofalo--Nhieu~\cite{DGN}, together with
the volume identity $|B_{CC}(p,r)|=b_nr^Q$,
there exist constants $c,C,r_0>0$ such that
\begin{equation}\label{eq:c2-perimeter}
  cr^{Q-1}\leq\mu(B_S(p,r))\leq Cr^{Q-1}
  \qquad(p\in S,\ 0<r<r_0).
\end{equation}
These bounds hold also when $p$ is characteristic. In particular,
$0<P:=\mu(S)<\infty$, and $\mu$ has no atoms.

Choosing a defining function which agrees with the
Euclidean signed distance near $S$, the perimeter
measure in \cite[Definition~4.7]{DGN} coincides with
$dP_H$.

By the trace theorem of Danielli--Garofalo--Nhieu
\cite[Theorem~12.4]{DGN}, applied with $p=2$ and
$\beta=1/2$, there exists a bounded linear trace operator
\[
  T:V\longrightarrow B^{1/2}_{2,2}(S,d,\mu).
\]
By \cite[Definition~1.3]{DGN}, with $s=1$, and the
identity $|B_{CC}(x,r)|=b_nr^Q$, we obtain
\begin{equation}\label{eq:c2-besov}
  \|Tu\|_B^2+[Tu]_{1/2}^2\leq C\|u\|_V^2,
\end{equation}
where
\[
  [f]_{1/2}^2
  =\iint_{\substack{x,y\in S\\0<d(x,y)<r_0}}
     \frac{|f(x)-f(y)|^2}{d(x,y)^Q}\,d\mu(x)\,d\mu(y).
\]
The trace agrees with restriction on ambient
smooth functions. Their restrictions to $\Omega$ are dense in $V$ by \cite[Theorem~1.3]{Nhieu}, which gives uniqueness.

We now prove compactness. Fix $0<r<r_0/2$ and choose a maximal $r$-separated set $\{p_1,\ldots,p_M\}$ in the compact metric space $(S,d)$. Distinct centers are at distance at least $r$. By maximality, each point of $S$ lies within distance $r$ of a center.

Assign each point of $S$ to a nearest center. If several centers are at the same minimum distance from the point, assign it to the one with the smallest index among them. This gives a Borel partition $S=E_1\cup\cdots\cup E_M$. Separation of the centers and maximality give
\[
  B_S(p_i,r/2)\subset E_i
  \subset B_S(p_i,r).
\]
Consequently,
\[
  \operatorname{diam}E_i\leq2r,\qquad
  \mu(E_i)\geq c' r^{Q-1}
\]
by \eqref{eq:c2-perimeter}. Define the boundary averaging operator
$P_r:B\to B$ by
\[
  (P_rf)|_{E_i}=f_{E_i}
  :=\frac{1}{\mu(E_i)}\int_{E_i}f\,d\mu .
\]
Its range is contained in the span of
$\mathbf 1_{E_1},\ldots,\mathbf 1_{E_M}$, so $P_r$ has finite rank.

Furthermore, we have
\begin{equation*}
    \begin{aligned}
  \|f-P_rf\|_B^2
  &=\sum_{i=1}^M\int_{E_i}|f-f_{E_i}|^2d\mu\\
  &=\sum_{i=1}^M \bigl(\int_{E_i}|f|^2d\mu-\frac{|\int_{E_i}f d\mu|^2}{\mu(E_i)}\bigr)\\
  &=\sum_{i=1}^M\frac{1}{2\mu(E_i)}
       \iint_{E_i\times E_i}
       |f(x)-f(y)|^2\,d\mu(x)d\mu(y)\\
  &\leq \frac{(2r)^Q}{2c'r^{Q-1}}
       \sum_{i=1}^M
       \iint_{\substack{x,y\in E_i\\x\ne y}}
       \frac{|f(x)-f(y)|^2}{d(x,y)^Q}\,d\mu(x)d\mu(y)\\
  &\leq Cr[f]_{1/2}^2 .
\end{aligned}
\end{equation*}

Taking $f=Tu$ and applying \eqref{eq:c2-besov}, we obtain
\begin{equation}\label{eq:1}
     \|Tu-P_rTu\|_B^2\leq Cr\|u\|_V^2.
\end{equation}
Thus $\|T-P_rT\|_{V\to B}\leq Cr^{1/2}\to0$ as $r\to 0$. For each fixed $r>0$ sufficiently small, the range of $P_rT$ is contained in the finite-dimensional space
$\operatorname{span}\{\mathbf{1}_{E_1},\ldots,\mathbf{1}_{E_M}\}$,
so $P_rT:V\to B$ is compact.
Since $\|T-P_rT\|_{V\to B}\leq Cr^{1/2}\to0$ as $r\to 0$, $T$ is an operator-norm limit of compact operators and is therefore compact.

It remains to prove that $T(V)$ is dense in $B=L^2(S,\mu)$.
Let $\mathcal P$ denote the real polynomials in the Euclidean
coordinates $(x,y,t)$ of $\mathbb H^n$. For each $p\in\mathcal P$,
both $p$ and its first horizontal derivatives are bounded on the
compact set $\overline{\Omega}$, so $p|_\Omega\in V$. Since $T$
agrees with boundary restriction on smooth functions, we have
\[
  T(p|_\Omega)=p|_S .
\]

The polynomial restrictions $p|_S$ form an algebra containing the
constants. They also separate the points of $S$, since any two
distinct points differ in at least one Euclidean coordinate.
By the Stone--Weierstrass theorem, these restrictions are therefore
uniformly dense in $C(S)$.

Now fix $g\in B$ and $\varepsilon>0$. Since $\mu$ is a finite Radon
measure on the compact set $S$, there exists $f\in C(S)$ such that
$\|g-f\|_B<\varepsilon/2$. By the uniform density just proved, we
can choose $p\in\mathcal P$ such that
\[
  \sup_{q\in S}|f(q)-p(q)|<\frac{\varepsilon}{2\sqrt{\mu(S)}} .
\]
Taking $u=p|_\Omega$, so that $Tu=p|_S$, we obtain
\[
\begin{aligned}
  \|g-Tu\|_B
  &\leq \|g-f\|_B
    +\left(\int_S |f(q)-p(q)|^2\,d\mu(q)\right)^{1/2}\\
  &\leq \|g-f\|_B
    +\sqrt{\mu(S)}\sup_{q\in S}|f(q)-p(q)|
  <\varepsilon .
\end{aligned}
\]
Thus every $g\in B$ can be approximated in the $B$-norm by traces
of functions in $V$, which proves $\overline{T(V)}=B$.
\end{proof}

Now we start the proof of Theorem \ref{thm:horizontal-steklov-spectrum}.
\begin{proof}
If $a(u,u)=0$, then $X_j u=Y_j u=0$ in distributions for every $j$.
The commutator relation
\[
  [X_j,Y_j]=-4\partial_t
\]
implies $\partial_tu=0$. The formulas for $X_j$ and $Y_j$ then give
$\partial_{x_j}u=\partial_{y_j}u=0$. Since $\Omega$ is connected,
$u$ is constant almost everywhere.

Let $u_\Omega=|\Omega|^{-1}\int_\Omega u\,dV$. The compact embedding
$V\hookrightarrow L^2(\Omega)$ \cite[Theorem~1.7]{Nhieu} implies
\[
  \|u-u_\Omega\|_{L^2(\Omega)}^2\leq C a(u,u).
\]
Indeed, if this failed, there would be a sequence with volume mean
zero, unit $L^2(\Omega)$ norm, and energy tending to zero. A
subsequence would converge weakly in $V$ and strongly in
$L^2(\Omega)$. Its limit would have zero energy and zero mean, hence
would be zero. This contradicts its unit $L^2(\Omega)$ norm.

For $g\in B$, write $m_S(g)=P^{-1}\int_Sg\,d\mu$ and set
\[
  B_0=\{g\in B:m_S(g)=0\},\qquad
  V_0=T^{-1}(B_0),\qquad K=\ker T .
\]
For $u\in V_0$, put $w=u-u_\Omega$. The preceding inequality gives
$\|w\|_V\leq C a(u,u)^{1/2}$. Since $m_S(Tu)=0$ and $T1=1$,
\[
  P|u_\Omega|
  =\left|\int_S Tw\,d\mu\right|
  \leq P^{1/2}\|Tw\|_B
  \leq C P^{1/2}\|w\|_V .
\]
Since $u=w+u_\Omega$ and the horizontal gradient of a constant
vanishes, we obtain
\[
  \|u\|_V
  \leq \|w\|_V+|\Omega|^{1/2}|u_\Omega|
  \leq C\|w\|_V
  \leq C a(u,u)^{1/2}.
\]
Conversely, $a(u,u)^{1/2}\leq\|u\|_V$ by the definition of
$\|\cdot\|_V$. Hence
\begin{equation}\label{eq:2}
    C^{-1}\|u\|_V\leq a(u,u)^{1/2}\leq\|u\|_V
  \qquad (u\in V_0).
\end{equation}
In particular, the symmetric bilinear form $a$ is positive definite
on $V_0$, and its induced norm is equivalent to $\|\cdot\|_V$.
Since $V_0=\ker(m_S\circ T)$ is closed in $V$, it is complete in
either norm. Thus $(V_0,a)$ is a Hilbert space. The same conclusion
holds for $K=\ker T$, which is a closed subspace of $V_0$.

Let $\mathcal T=T(V)$. Given $\varphi\in\mathcal T$, choose
$w\in V$ with $Tw=\varphi$. By Lax--Milgram on $K$, there is a
unique $k\in K$ such that
\[
  a(k,\zeta)=a(w,\zeta)\qquad(\zeta\in K).
\]
Set $h_\varphi=w-k$. Then
\[
  Th_\varphi=\varphi,\qquad a(h_\varphi,\zeta)=0
  \quad\text{for every }\zeta\in K.
\]
These properties determine $h_\varphi$ uniquely, since the difference
of two such extensions belongs to $K$ and has zero energy.
Testing against $C_c^\infty(\Omega)\subset K$ gives
$\Delta_bh_\varphi=0$ in distributions. Moreover, if $Tv=\varphi$,
then $v-h_\varphi\in K$, so
\[
  a(v,v)=a(h_\varphi,h_\varphi)
         +a(v-h_\varphi,v-h_\varphi).
\]
Hence $h_\varphi$ is the unique minimum-energy extension of $\varphi$.

We put $\varphi\in D(\Lambda_H)$ and $\Lambda_H\varphi=g$ whenever
$\varphi\in\mathcal T$, $g\in B$, and
\begin{equation}\label{eq:c2-dtn}
  a(h_\varphi,v)=(g,Tv)_B\qquad(v\in V).
\end{equation}
The left-hand side depends only on $Tv$. The function $g$ is unique
because $T(V)$ is dense in $B$. Taking $v=1$ gives
$\int_Sg\,d\mu=0$, so $g\in B_0$.

For each $g\in B_0$, Lax--Milgram on $V_0$ gives a unique
$Rg\in V_0$ such that
\begin{equation}\label{eq:c2-neumann}
  a(Rg,v)=(g,Tv)_B\qquad(v\in V_0),\qquad
  \|Rg\|_V\leq C\|g\|_B .
\end{equation}
Here $g\in B_0$ is the flux compatibility condition, and
$Rg\in V_0$ fixes the additive constant. For arbitrary $v\in V$,
apply the identity to $v-m_S(Tv)$. Since $(g,1)_B=0$, it follows
that \eqref{eq:c2-neumann} holds for every $v\in V$.

Define $N:B_0\to B_0$ by $Ng=T(Rg)$. The solution map $R$ is
bounded and linear, and the trace $T$ is compact. Consequently
$N=TR$ is compact. For $f,g\in B_0$, testing the two Neumann
equations against each other's solutions gives
\[
  (Nf,g)_B=a(Rf,Rg)=(f,Ng)_B,\qquad
  (Ng,g)_B=a(Rg,Rg)\geq0 .
\]
Thus $N$ is self-adjoint and nonnegative. If $Ng=0$, then
$a(Rg,Rg)=0$ and coercivity implies $Rg=0$. It follows from
\eqref{eq:c2-neumann} that $g$ is orthogonal to $T(V)$, hence
$g=0$. Thus $N$ is injective, and
$(\operatorname{Ran}N)^\perp=\ker N=\{0\}$ in $B_0$.

We now identify the relation between the two boundary operators.
For $g\in B_0$, equation \eqref{eq:c2-neumann} gives $a(Rg,K)=0$.
Hence $Rg=h_{Ng}$ and $\Lambda_H(Ng)=g$. Conversely, suppose
$\Lambda_H\varphi=g$. Then $h_\varphi-m_S(\varphi)$ belongs to $V_0$
and solves \eqref{eq:c2-neumann}. Uniqueness gives
\[
  h_\varphi-m_S(\varphi)=Rg,\qquad
  \varphi=m_S(\varphi)+Ng .
\]
Since constants have zero conormal data, this proves
\begin{equation}\label{eq:c2-inverse}
  D(\Lambda_H)=\mathbb R1\oplus\operatorname{Ran}N,\qquad
  \Lambda_H(c+Ng)=g .
\end{equation}

Since $\mu$ is nonatomic and $0<P<\infty$, the space $B_0$ is
infinite-dimensional. By the spectral theorem for compact
self-adjoint operators and the injectivity of $N$, there is an
orthonormal basis $(\psi_j)_{j\geq1}$ of $B_0$ such that
\[
  N\psi_j=\eta_j\psi_j,\qquad
  \eta_1\geq\eta_2\geq\cdots>0,\qquad \eta_j\longrightarrow0 .
\]
Each positive eigenvalue has finite multiplicity. Put
\[
  \psi_0=P^{-1/2}1,\qquad \sigma_0=0,\qquad
  \sigma_j=\eta_j^{-1}\quad(j\geq1).
\]
Equation \eqref{eq:c2-inverse} gives
$\Lambda_H\psi_j=\sigma_j\psi_j$. In fact, for
$\varphi=\sum_{j\geq0}c_j\psi_j\in B$, the zero-mean part of
$\varphi$ belongs to $\operatorname{Ran}N$ exactly when
$(c_j/\eta_j)_{j\geq1}\in\ell^2$. Therefore
\[
  \varphi\in D(\Lambda_H)
  \quad\Longleftrightarrow\quad
  \sum_{j\geq1}\sigma_j^2|c_j|^2<\infty,\qquad
  \Lambda_H\varphi=\sum_{j\geq1}\sigma_jc_j\psi_j
  \quad(\varphi\in D(\Lambda_H)).
\]
Thus $\Lambda_H$ is the nonnegative self-adjoint diagonal operator
on its maximal domain. The diagonal entries of
$(I+\Lambda_H)^{-1}$ are $(1+\sigma_j)^{-1}\to0$, so its
resolvent is compact.

It remains to identify the boundary eigenfunctions with the weak
Steklov eigenfunctions. Suppose $u\ne0$ satisfies
\eqref{eq:weak-horizontal-steklov}. Taking $v=u$ gives
$a(u,u)=\sigma\|Tu\|_B^2$. If $Tu=0$, then $u$ has zero energy
and is a constant with zero trace, a contradiction. Thus $Tu\ne0$
and $\sigma\geq0$. Testing with $v\in K$ gives $u=h_{Tu}$. Hence
\[
  \Lambda_H(Tu)=\sigma Tu .
\]
For $\sigma>0$, testing with $v=1$ also gives $Tu\in B_0$.
Consequently \eqref{eq:c2-inverse} yields the reciprocal relation
\[
  N(\sigma Tu)=Tu,\qquad N(Tu)=\sigma^{-1}Tu .
\]
Conversely, if $\Lambda_H\varphi=\sigma\varphi$, its harmonic
extension $h_\varphi$ satisfies \eqref{eq:weak-horizontal-steklov}
by \eqref{eq:c2-dtn}. Thus trace and harmonic extension are mutually
inverse on each eigenspace and preserve multiplicity.

At $\sigma=0$ the weak eigenfunctions are precisely the constants.
For $j\geq1$, take $u_j=\eta_j^{-1}R\psi_j$, and take
$u_0=P^{-1/2}$ on $\Omega$. Then $Tu_j=\psi_j$ for every $j$.
This proves \eqref{eq:horizontal-steklov-spectrum} and the
orthonormal basis assertion.

For $u\in V$, put $c_j=(Tu,\psi_j)_B$. From the weak eigenvalue
equations,
\[
  a(u,u_j)=\sigma_jc_j,\qquad
  a(u_i,u_j)=\sigma_j\delta_{ij}.
\]
For each $m\geq1$, expanding the following nonnegative quantity gives
\[
  0\leq a\left(u-\sum_{j=1}^m c_j u_j,\,
               u-\sum_{j=1}^m c_j u_j\right)
    =a(u,u)-\sum_{j=1}^m\sigma_j|c_j|^2 .
\]
If $k\geq1$ and $c_0=\cdots=c_{k-1}=0$, letting $m\to\infty$
and using Parseval's identity in $B$ yields
\[
  a(u,u)\geq\sum_{j\geq k}\sigma_j|c_j|^2
  \geq\sigma_k\sum_{j\geq k}|c_j|^2
  =\sigma_k\|Tu\|_B^2 .
\]
Equality holds at $u=u_k$. For $k=0$, the unconstrained minimum
is zero and is attained by $u_0$. This proves
\eqref{eq:spec-orthogonal-minimum}.

Finally, take an admissible subspace $E$ of dimension $k+1$.
The $k$ linear conditions $(Tu,\psi_j)_B=0$, $0\leq j<k$, have
a nonzero solution $u\in E$. Since $E\cap\ker T=\{0\}$, this
solution has nonzero trace. Hence the maximum of
$\mathcal R_\Omega$ on $E\setminus\{0\}$ is at least $\sigma_k$.
This maximum exists because $v\mapsto\|Tv\|_B$ is a norm on the
finite-dimensional space $E$.

On $E_k=\operatorname{span}\{u_0,\ldots,u_k\}$ the traces are
linearly independent. For $v=\sum_{j=0}^k b_j u_j\ne0$,
\[
  \mathcal R_\Omega(v)
  =\frac{\sum_{j=0}^k\sigma_j|b_j|^2}
         {\sum_{j=0}^k|b_j|^2}
  \leq\sigma_k .
\]
Taking $v=u_k$ gives equality. This proves
\eqref{eq:horizontal-steklov-minmax}.
\end{proof}

\section{Proof of Theorem \ref{thm:horizontal-steklov-annular}}
The proof relies on the following annular decomposition
theorem of Grigor'yan, Netrusov, and
Yau~\cite[Theorem~1.1]{GNY}.

\begin{lem}\label{thm:GNY-annular-decomposition}
Let $(X,d)$ be a metric space in which every ball is precompact.
Assume that there exists an integer $N\geq 1$ such that every ball
of radius $r>0$ in $X$ can be covered by at most $N$ balls of
radius $r/2$. Let $\mu$ be a finite nonatomic Radon measure on $X$
with $\mu(X)>0$. For $a\in X$ and $0\leq r<R<\infty$, write\\
\[
A(a;r,R)=\{x\in X:r\leq d(x,a)<R\},
\qquad
2A(a;r,R)=A(a;r/2,2R).
\]
Then there exists a constant $c_N>0$, depending only on $N$, such
that for each integer $m\geq 1$ there exist $m$ annuli
$A_1,\ldots,A_m$ satisfying
\[
\mu(A_i)\geq \frac{c_N}{m}\,\mu(X)
\qquad \forall 1\leq i\leq m,
\]
and
\[
2A_i\cap 2A_j=\varnothing
\qquad \forall i\neq j.
\]
\end{lem}
Now we start the proof of Theorem \ref{thm:horizontal-steklov-annular}.

\begin{proof}
Fix an integer $k\geq 1$. Write $S=\partial\Omega$, $Q=2n+2$, and
\[
P=P_H(\Omega)=\int_S dP_H.
\]
For $u\in W_H^{1,2}(\Omega)$ with $Tu\neq 0$, let
\[
\mathcal R_\Omega(u)
=
\frac{\displaystyle\int_\Omega |\nabla^Hu|_H^2\,dV}
     {\displaystyle\int_S |Tu|^2\,dP_H}.
\]
Since the eigenvalues are indexed starting with $\sigma_0^H(\Omega)=0$,
the min--max characterization \eqref{eq:horizontal-steklov-minmax} reads
\[
\sigma_k^H(\Omega)
=
\min_{\substack{E\subset W_H^{1,2}(\Omega),\ \dim E=k+1\\
                E\cap\ker T=\{0\}}}
\ \max_{u\in E\setminus\{0\}}\mathcal R_\Omega(u).
\]
For $p,q\in\mathbb H^n$, let
\[
d_K(p,q)=\rho(p^{-1}q),
\qquad
\rho(z,t)=\bigl(|z|^4+t^2\bigr)^{1/4},
\]
where $z=(x,y)\in\mathbb R^{2n}$. Denote the corresponding balls by
$B_K(p,r)$ and put $v_n=|B_K(0,1)|$. Furthermore, we know that
\[
|B_K(p,r)|=v_n r^Q.
\]
First we prove that $(\mathbb H^n,d_K)$ satisfies the covering hypothesis of the annular decomposition theorem.

Let $p_1,\ldots,p_M$ be a maximal $\frac{r}{2}$-separated family in $B_K(p,r)$, which means $d_K(p_i,p_j)\geq \frac{r}{2}$, for any $i\neq j$ and this condition will not hold if we add another point $p_{M+1}$ to the set.
Hence it's easy to find that the balls $B_K(p_j,r/4)$ are pairwise disjoint and contained in
$B_K(p,5r/4)$. Thus we have
\[
M v_n(r/4)^Q\leq v_n(5r/4)^Q,
\qquad\text{which yields}\qquad M\leq 5^Q.
\]
By maximality, we have $ B_K(p,r) \subseteq \bigcup_{i=1}^{M} B_K(p_i,r/2)$. Moreover, every Kor\'anyi ball is relatively compact.

Define a measure $\mu$ on $\mathbb H^n$ by
\[
\mu(F)=\int_{F\cap S}dP_H
\qquad\text{for every Borel set }F\subset\mathbb H^n.
\]
Since $S$ is compact and of class $C^{2}$, the horizontal perimeter
measure has a bounded density with respect to Euclidean surface
measure on $S$. Thus $\mu$ is a finite nonatomic Radon measure, with
$\mu(\mathbb H^n)=P>0$.

Apply Lemma \ref{thm:GNY-annular-decomposition} to
$(\mathbb H^n,d_K,\mu)$ with $m=2k$. We obtain annuli
\[
A_i=\{q\in\mathbb H^n:r_i\leq d_K(p_i,q)<R_i\},
\qquad 0\leq r_i<R_i,
\qquad 1\leq i\leq 2k,
\]
such that
\begin{equation}\label{eq:annular-proof-mass}
\mu(A_i)\geq \frac{c_n}{2k}\,P
\qquad (1\leq i\leq 2k),
\end{equation}
and the doubled annuli
\[
2A_i=\{q\in\mathbb H^n:r_i/2\leq d_K(p_i,q)<2R_i\}
\]
are pairwise disjoint. Here $c_n>0$ depends only on the covering
constant, and hence only on $n$.

By disjointness,
\[
\sum_{i=1}^{2k}|\Omega\cap 2A_i|\leq |\Omega|.
\]
If there exist such $k$ intersections had strict larger volume than $\frac{|\Omega|}{k}$, their total volume would exceed $|\Omega|$. Thus at most $k-1$ intersections have volume greater than $|\Omega|/k$. In another word, at least we can find $k+1$ annuli satisfying both
\eqref{eq:annular-proof-mass} and
\begin{equation}\label{eq:annular-proof-volume}
|\Omega\cap 2A_i|\leq \frac{|\Omega|}{k},
\qquad 1\leq i\leq k+1.
\end{equation}

Next, we start the construction of the test functions.
For each selected $k+1$ annulus, set $s_i(q)=d_K(p_i,q)$. When $r_i>0$,
define $\phi_i(q)=h_i(s_i(q))$, where
\[
h_i(s)=
\begin{cases}
0, & 0\leq s\leq r_i/2,\\[2pt]
2s/r_i-1, & r_i/2<s<r_i,\\[2pt]
1, & r_i\leq s\leq R_i,\\[2pt]
2-s/R_i, & R_i<s<2R_i,\\[2pt]
0, & s\geq 2R_i.
\end{cases}
\]
When $r_i=0$, the annulus is a ball and we use only the outer
transition region, setting
\[
h_i(s)=
\begin{cases}
1, & 0\leq s\leq R_i,\\[2pt]
2-s/R_i, & R_i<s<2R_i,\\[2pt]
0, & s\geq 2R_i.
\end{cases}
\]
In both cases, $0\leq\phi_i\leq 1$, $\phi_i=1$ on $A_i$, and
$\{\phi_i>0\}\subset 2A_i$. Each $\phi_i$ is constant near its
center, and $s_i$ is smooth away from that center. It follows that
$\phi_i$ is locally Lipschitz in Euclidean coordinates and has
compact support. In particular, its restriction to $\Omega$ belongs
to $W_H^{1,2}(\Omega)$. We use the same symbol for this restriction.
Since $\phi_i$ is continuous on $\overline\Omega$, its trace agrees
with its boundary restriction $dP_H$-almost everywhere. Therefore
\begin{equation}\label{eq:annular-proof-trace}
\int_S |T\phi_i|^2\,dP_H
\geq \int_{S\cap A_i}1\,dP_H
=\mu(A_i)
\geq \frac{c_n}{2k}\,P.
\end{equation}

With the normalization
$X_j=\partial_{x_j}+2y_j\partial_t$ and
$Y_j=\partial_{y_j}-2x_j\partial_t$, direct differentiation gives
\[
X_j\rho=\frac{|z|^2x_j+t y_j}{\rho^3},
\qquad
Y_j\rho=\frac{|z|^2y_j-t x_j}{\rho^3}
\]
away from the origin. Summing the squares yields
\[
|\nabla^H\rho|_H^2
=
\frac{|z|^2(|z|^4+t^2)}{\rho^6}
=
\frac{|z|^2}{\rho^2}
\leq 1.
\]
By left invariance, $|\nabla^H s_i|_H\leq 1$ almost everywhere.
The chain rule therefore gives, for $r_i>0$,
\[
|\nabla^H\phi_i|_H
\leq
\begin{cases}
2/r_i, & r_i/2<s_i<r_i,\\[2pt]
1/R_i, & R_i<s_i<2R_i,\\[2pt]
0, & \text{elsewhere},
\end{cases}
\qquad \text{-almost everywhere}.
\]
For $r_i=0$, only the outer transition contributes.

We first estimate the $Q$-energy. The inner transition is contained
in $B_K(p_i,r_i)$ and the outer transition is contained in
$B_K(p_i,2R_i)$. Thus, when $r_i>0$,
\begin{align*}
\int_{\mathbb H^n}|\nabla^H\phi_i|_H^Q\,dV
&\leq
\left(\frac{2}{r_i}\right)^Q |B_K(p_i,r_i)|
+
\left(\frac{1}{R_i}\right)^Q |B_K(p_i,2R_i)|\\
&=2^Qv_n+2^Qv_n
=2^{Q+1}v_n.
\end{align*}
The same upper bound holds when $r_i=0$, by omitting the first term.

Since $Q=2n+2>2$ and by using H\"older's inequality, we have
\begin{align}
\int_\Omega |\nabla^H\phi_i|_H^2\,dV
&\leq
\left(\int_{\Omega\cap 2A_i}|\nabla^H\phi_i|_H^Q\,dV\right)^{\frac{2}{Q}}
|\Omega\cap 2A_i|^{\frac{Q-2}{Q}} \notag\\
&\leq
(2^{Q+1}v_n)^{\frac{2}{Q}}
\left(\frac{|\Omega|}{k}\right)^{\frac{Q-2}{Q}},
\label{eq:annular-proof-energy}
\end{align}

Combining \eqref{eq:annular-proof-trace} and
\eqref{eq:annular-proof-energy}, we obtain
\begin{align}
\mathcal R_\Omega(\phi_i)
&\leq
\frac{2k}{c_nP}\,
(2^{Q+1}v_n)^{\frac{2}{Q}}
\left(\frac{|\Omega|}{k}\right)^{\frac{Q-2}{Q}} \notag\\
&=
\frac{2(2^{Q+1}v_n)^{\frac{2}{Q}}}{c_n}\,
\frac{k^{\frac{2}{Q}}|\Omega|^{\frac{Q-2}{Q}}}{P},
\qquad 1\leq i\leq k+1.
\label{eq:annular-proof-quotient}
\end{align}

Finally, let
\[
E=\operatorname{span}\{\phi_1,\ldots,\phi_{k+1}\}
\subset W_H^{1,2}(\Omega).
\]
The sets $2A_i$ are pairwise disjoint. Hence, $\forall $$i\neq j$,
\begin{equation*}
    (T\phi_i)(T\phi_j)=0 \quad \text{almost everywhere on }S,
\end{equation*}
and
\begin{equation*}
    \langle\nabla^H\phi_i,\nabla^H\phi_j\rangle_H=0
\quad \text{almost everywhere in }\Omega.
\end{equation*}
By \eqref{eq:annular-proof-trace}, each $T\phi_i$ has positive
$L^2(S,dP_H)$ norm. The traces are therefore nonzero and mutually
orthogonal. In particular, $\dim E=k+1$ and $E\cap\ker T=\{0\}$.

For every $u=\sum_{i=1}^{k+1}a_i\phi_i\in E\setminus\{0\}$, the
vanishing of the mixed terms gives
\[
\mathcal R_\Omega(u)
=
\frac{\displaystyle
      \sum_{i=1}^{k+1}a_i^2
      \int_\Omega|\nabla^H\phi_i|_H^2\,dV}
     {\displaystyle
      \sum_{i=1}^{k+1}a_i^2
      \int_S|T\phi_i|^2\,dP_H}
\leq
\max_{1\leq i\leq k+1}\mathcal R_\Omega(\phi_i).
\]
Applying the min--max principle to $E$ and using
\eqref{eq:annular-proof-quotient}, we conclude that
\[
\sigma_k^H(\Omega)P_H(\Omega)
\leq K_n\,k^{2/Q}|\Omega|^{(Q-2)/Q},
\qquad
K_n=\frac{2}{c_n}\bigl(2^{Q+1}v_n\bigr)^{2/Q}.
\]
Both $c_n$ and $v_n$ depend only on $n$, which proves the theorem.
\end{proof}

\section{Proof of Theorem \ref{thm:horizontal-steklov-coordinates}}

\begin{proof}
Write $S=\partial\Omega$ and $P=P_H(\Omega)$.
Let $u_0,u_1,\ldots$ be real horizontal Steklov eigenfunctions
corresponding to $\sigma_0^H(\Omega),\sigma_1^H(\Omega),\ldots$,
chosen so that their traces $\psi_j=Tu_j$ form an orthonormal basis
of $L^2(S,dP_H)$, with $\psi_0=P^{-1/2}$.

Write $p=(z,t)\in\mathbb H^n$, where
$z=(x_1,\ldots,x_n,y_1,\ldots,y_n)\in\mathbb R^{2n}$, and set
\[
  \bar z=\frac{1}{P}\int_S z\,dP_H.
\]
For each $e\in\mathbb R^{2n}$, define
\[
  f_e(p)=e\cdot(z-\bar z),
\]
where the dot denotes the standard Euclidean inner product on
$\mathbb R^{2n}$. Since $f_e$ is smooth, we also write $f_e$ for its
trace on $S$. By the definition of $\bar z$,
\[
  \int_S f_e\,dP_H=0.
\]
Thus $f_e$ is orthogonal to $\psi_0$ for every $e\in\mathbb R^{2n}$.
For $1\leq i\leq 2n-1$, set
\[
  b_i=\int_S (z-\bar z)\psi_i\,dP_H\in\mathbb R^{2n}.
\]
Then
\[
  \int_S f_e\psi_i\,dP_H=e\cdot b_i.
\]

We choose an orthonormal basis $e_1,\ldots,e_{2n}$ of $\mathbb R^{2n}$
in the order $j=2n,2n-1,\ldots,1$. At step $j$, choose a unit vector
$e_j$ orthogonal both to $b_1,\ldots,b_{j-1}$ and to the previously
chosen vectors $e_{j+1},\ldots,e_{2n}$. This is possible because these
vectors span a subspace of dimension at most
\[
  (j-1)+(2n-j)=2n-1.
\]
Consequently, the functions $f_j=f_{e_j}$ satisfy
\begin{equation}\label{eq:coord-test-orthogonality}
  \int_S f_j\psi_i\,dP_H=0
  \qquad (0\leq i<j\leq 2n).
\end{equation}

Let $(Z_1,\ldots,Z_{2n})=(X_1,\ldots,X_n,Y_1,\ldots,Y_n)$ be the
standard orthonormal horizontal frame. Since each $z_\beta$ is
independent of $t$, we have $Z_\alpha z_\beta=\delta_{\alpha\beta}$.
It follows that
\[
  W_j:=\nabla^H f_j
  =\sum_{\alpha=1}^{2n}(e_j)_\alpha Z_\alpha,
  \qquad
  \langle W_i,W_j\rangle_H=e_i\cdot e_j=\delta_{ij}.
\]
In particular, $W_1,\ldots,W_{2n}$ form an orthonormal horizontal
frame, and
\[
  \int_\Omega |\nabla^H f_j|_H^2\,dV=|\Omega|
  \qquad (1\leq j\leq 2n).
\]

We take divergence with respect to the volume measure
$dV=dx\,dy\,dt$. Thus,
for each $1\leq i\leq n$,
\[
  \operatorname{div}X_i
  =\partial_{x_i}(1)+\partial_t(2y_i)=0,
  \qquad
  \operatorname{div}Y_i
  =\partial_{y_i}(1)+\partial_t(-2x_i)=0.
\]
Since the coefficients $(e_j)_\alpha$ in
$W_j=\sum_{\alpha=1}^{2n}(e_j)_\alpha Z_\alpha$ are constant,
we obtain $\operatorname{div}W_j=0$. Using the product rule and
the identity $W_j=\nabla^H f_j$, we conclude that
\[
  \operatorname{div}(f_jW_j)
  =W_j f_j+f_j\operatorname{div}W_j
  =\langle\nabla^H f_j,W_j\rangle_H
  =|W_j|_H^2=1.
\]
Let $\Sigma$ denote the characteristic set of $S$. Applying the
divergence theorem to $f_jW_j$, we obtain
\[
  |\Omega|
  =\int_S f_j\langle W_j,\nu_E\rangle_E\,dS_E
  =\int_{S\setminus\Sigma}
       f_j\langle W_j,\nu_H\rangle_H\,dP_H.
\]
Here the Euclidean normal flux vanishes on $\Sigma$, since
$W_j(p)\in H_p\subset T_pS$ at every characteristic point $p$.
Put $n_j=\langle W_j,\nu_H\rangle_H$ off $\Sigma$, extend it by zero
on $\Sigma$, and write
\[
  I_j=\int_S f_j^2\,d\mu,\qquad J_j=\int_S n_j^2\,d\mu .
\]
The flux identity and Cauchy--Schwarz give
\begin{equation}\label{eq:coord-flux-estimate}
  0<|\Omega|^2=\left(\int_S f_j n_j\,d\mu\right)^2\leq I_jJ_j .
\end{equation}
Thus $I_j>0$. By \eqref{eq:coord-test-orthogonality},
$f_j$ is admissible in \eqref{eq:spec-orthogonal-minimum}, and
\begin{equation}\label{eq:coord-chain}
  \sigma_j^H(\Omega)\leq \mathcal R_\Omega(f_j)
    =\frac{|\Omega|}{I_j}\leq\frac{J_j}{|\Omega|}.
\end{equation}
Since $\sum_{j=1}^{2n} n_j^2=|\nu_H|_H^2=1$ on $S\setminus\Sigma$
and $\mu(\Sigma)=0$, we have $\sum_{j=1}^{2n}J_j=P$. Hence
\[
  \sum_{j=1}^{2n}\sigma_j^H(\Omega)
    \leq \sum_{j=1}^{2n}\frac{|\Omega|}{I_j}
    \leq\frac{P}{|\Omega|}.
\]

Moreover, if the sum were equal to $P/|\Omega|$, both inequalities in
\eqref{eq:coord-chain} would be equalities for every $j$.
Equality in \eqref{eq:coord-flux-estimate}, together with the sign
and value of the flux, would give
\[
  n_j=\frac{\int_S f_j n_j\,d\mu}{I_j} f_j
      =\frac{|\Omega|}{I_j}f_j
      =\sigma_j^H(\Omega) f_j
  \quad\text{for $\mu$-almost every point of }S .
\]
Squaring and summing yields
\begin{equation}\label{eq:coord-ellipsoid}
  q(z):=\sum_{j=1}^{2n}\bigl(\sigma_j^H(\Omega)\bigr)^2
           \bigl(e_j\cdot(z-\bar z)\bigr)^2=1
  \quad\text{for $\mu$-almost every }(z,t)\in S .
\end{equation}
The function $(z,t)\mapsto q(z)$ is continuous and
$\operatorname{supp}\mu=S$ by \eqref{eq:c2-perimeter}. Thus
\eqref{eq:coord-ellipsoid} holds everywhere on $S$, including $\Sigma$.
No continuity of $\nu_H$ at characteristic points is needed.

Let $\pi(z,t)=z$. For each $z\in\pi(\Omega)$ the vertical section
$\{t:(z,t)\in\Omega\}$ is a nonempty bounded open subset of
$\mathbb R$. The upper endpoint of any component gives a point
$(z,t_*)\in S$. Consequently $q=1$ on the nonempty open set
$\pi(\Omega)\subset\mathbb R^{2n}$. This is impossible since
$\partial_{e_j}^2 q=2(\sigma_j^H(\Omega))^2>0$ for each $j$.
This proves \eqref{eq:horizontal-steklov-coordinate-sum}.

Finally, monotonicity gives, for $1\leq k\leq 2n$,
\[
  (2n-k+1)\sigma_k^H(\Omega)
  \leq\sum_{j=k}^{2n}\sigma_j^H(\Omega)
  \leq\sum_{j=1}^{2n}\sigma_j^H(\Omega)
  <\frac{P}{|\Omega|},
\]
which proves \eqref{eq:horizontal-steklov-coordinate}.
\end{proof}

It is natural to ask whether the upper bounds in
Theorem~\ref{thm:horizontal-steklov-coordinates}
can be improved on special domains.
In the following example, we show that, on
Kor\'anyi balls, the horizontal coordinate functions
yield a sharper upper bound for the first $2n$
positive horizontal Steklov eigenvalues.
We also observe that, in contrast to the Euclidean
case, these coordinate functions are not Steklov
eigenfunctions.

\begin{example}[Kor\'anyi balls]\label{ex:koranyi}
Let $D_R=B_K(0,R)=\{(z,t):|z|^4+t^2<R^4\}$, where $R>0$.
Its boundary is smooth and its characteristic points are
$(0,\pm R^2)$.

Write $r=|z|$ and $\mathcal J(x,y)=(y,-x)$. For the defining function
$F(z,t)=r^4+t^2-R^4$, the components of $\nabla^H F$ in the standard
horizontal frame form the vector $4(r^2 z+t\mathcal Jz)$. On the
boundary, $|\nabla^H F|_H=4R^2r$. On either graph
$t=\pm\sqrt{R^4-r^4}$, $r<R$, we therefore have
\[
 dP_H=\frac{|\nabla^H F|_H}{|\partial_t F|}\,dz
      =\frac{2R^2 r}{\sqrt{R^4-r^4}}\,dz .
\]
The equator $t=0$ has zero surface measure. The projected measure is
radial, so $\bar z=0$ and for each unit vector $e\in\mathbb R^{2n}$
\[
 I_R:=\int_{\partial D_R}(e\cdot z)^2\,dP_H
     =\frac{1}{2n}\int_{\partial D_R}|z|^2\,dP_H .
\]
Let $\omega_{2n-1}$ denote the area of the Euclidean unit sphere in
$\mathbb R^{2n}$ and $\mathrm B(a,b)=\int_0^1 s^{a-1}(1-s)^{b-1}\,ds$.
Polar integration with $s=(r/R)^4$ gives
\begin{align*}
 |D_R|&=2\omega_{2n-1}\int_0^R r^{2n-1}\sqrt{R^4-r^4}\,dr
    =\frac{\omega_{2n-1}}2 R^{2n+2}
        \mathrm B\left(\frac n2,\frac32\right),\\
 P_H(D_R)&=\omega_{2n-1}R^{2n+1}
        \mathrm B\left(\frac{2n+1}{4},\frac12\right),\\
 I_R&=\frac{2R^2\omega_{2n-1}}{n}
        \int_0^R\frac{r^{2n+2}}{\sqrt{R^4-r^4}}\,dr
     =\frac{\omega_{2n-1}}{2n}R^{2n+3}
        \mathrm B\left(\frac{2n+3}{4},\frac12\right).
\end{align*}
For any unit vector $e$, the energy of $f_e=e\cdot z$ is $|D_R|$.
The basis constructed in \eqref{eq:coord-test-orthogonality} thus gives
$\sigma_{2n}^H(D_R)\leq |D_R|/I_R$.

In fact no such $f_e$ is a Steklov eigenfunction. On the
noncharacteristic boundary its horizontal normal derivative is
\[
 \langle\nabla^H f_e,\nu_H\rangle_H
     =\frac{r^2(e\cdot z)+t(e\cdot\mathcal J z)}{R^2r}.
\]
For $z=-r\mathcal J e$ with $0<r<R$, the boundary value of $f_e$
is zero while the displayed derivative is $t/R^2\ne0$.
If $\sigma_{2n}^H(D_R)=|D_R|/I_R$, the last coordinate function
$f_{2n}$ in the chosen basis would minimize
\eqref{eq:spec-orthogonal-minimum}. Differentiating the quotient
along variations orthogonal in trace to $\psi_0,\ldots,\psi_{2n-1}$
gives the weak eigenvalue equation on that subspace. It also holds
against $u_0,\ldots,u_{2n-1}$ by their own eigenvalue equations
and orthogonality. These variations together span $V$, a contradiction.

For the second inequality below, sum the last inequality of
\eqref{eq:coord-chain} using $I_j=I_R$ for all $j$. Equality would
give $n_j=(|D_R|/I_R)f_j$ almost everywhere for every $j$.
By continuity and full support this would hold throughout the
noncharacteristic boundary, contradicting the same calculation.
We conclude that
\begin{equation}\label{eq:ball-quotient}
  \sigma_{2n}^H(D_R)
  <\frac{|D_R|}{I_R}
  =\frac{n}{R}\,
   \frac{\mathrm B(n/2,3/2)}{\mathrm B((2n+3)/4,1/2)}
  <\frac{P_H(D_R)}{2n|D_R|}.
\end{equation}
For example, when $n=1$ and $R=1$, the coordinate quotient
is approximately $0.89861$, whereas $P_H(D_1)/(2|D_1|)$ is
approximately $1.52552$.
\end{example}

\section{Proof of Theorem \ref{thm:isometric upper bound}}

We denote by $B_{CC}(p,r)$ the open ball of center
$p$ and radius $r$ with respect to $d_{CC}$. By left invariance and
homogeneity,
\[
  |B_{CC}(p,r)|=b_n r^Q,\qquad b_n=|B_{CC}(0,1)|.
\]
The constants $c_n,C_n>0$ below depend only on $n$ and may vary
from line to line. We use the same notation for an ambient smooth
function and its restriction to $\Omega$.

The following lemma gives a trial function near each point of a
suitable exterior layer of $\Omega$.

\begin{lem}\label{lem:hs-volume-cutoff}
Let $R>0$ and let $p\in\mathbb H^n$ satisfy
$R\leq d_{CC}(p,\Omega)\leq 2R$. Then there exists
$\varphi\in C_c^\infty(B_{CC}(p,5R))$ such that
\[
  0\leq\varphi\leq1,\qquad T\varphi\neq0,\qquad
  \mathcal R_\Omega(\varphi)\leq\frac{C_n}{R}.
\]
\end{lem}

\begin{proof}
For $x\in\mathbb H^n$ and $s>0$ put $v_x(s)=|\Omega\cap B_{CC}(x,s)|$.
Fix $\chi\in C_c^\infty(B_{CC}(0,2))$ such that $0\leq\chi\leq1$ and
$\chi=1$ on $\overline{B_{CC}(0,1)}$. Given $x\in B_{CC}(p,3R)$
and $0<r\leq R$, set
\[
  D=B_{CC}(x,r),\qquad
  \varphi_{x,r}(y)=\chi\bigl(\delta_{1/r}(x^{-1}y)\bigr).
\]
Then $\varphi_{x,r}=1$ on $D$ and
$\operatorname{supp}\varphi_{x,r}\subset B_{CC}(x,2r)\subset B_{CC}(p,5R)$.
Left invariance and the homogeneity of the horizontal vector fields
give $|\nabla^H\varphi_{x,r}|_H\leq C_n/r$. Hence
\[
  a(\varphi_{x,r},\varphi_{x,r})\leq \frac{C_n}{r^2}\,v_x(2r).
\]
If $0<v_x(r)\leq |D|/2$, the relative isoperimetric
inequality \cite[Theorem~6.3]{DGN} gives
\[
  v_x(r)^{(Q-1)/Q}
  =\min\{|\Omega\cap D|,|D\setminus\Omega|\}^{(Q-1)/Q}
  \leq C_n\,\mu(S\cap D).
\]
Since the trace agrees with restriction on smooth functions,
$\|T\varphi_{x,r}\|_B^2\geq\mu(S\cap D)>0$. Consequently,
\begin{equation}\label{eq:hs-volume-quotient}
  \mathcal R_\Omega(\varphi_{x,r})
  \leq\frac{C_n\,v_x(2r)}{r^2 v_x(r)^{(Q-1)/Q}}
  =C_n\,\frac{v_x(2r)}{v_x(r)}\,\frac{v_x(r)^{1/Q}}{r^2}.
\end{equation}

We now choose $x$ and $r$ to control both factors on the right.
Choose $q\in\Omega$ with $d_{CC}(p,q)<3R$ and join $p$ to $q$ by
a horizontal curve of length less than $3R$. The curve lies in
$B_{CC}(p,3R)$.
We claim that some point $x$ on this curve and some $0<r\leq R$
satisfy
\begin{equation}\label{eq:hs-volume-choice}
  v_x(r)=\frac{b_n}{2}\left(\frac{r^2}{R}\right)^Q,
  \qquad
  v_x(2r)\leq 2^{2Q+1}v_x(r).
\end{equation}
The function $(x,s)\mapsto v_x(s)$ is continuous by the triangle
inequality and the volume formula for balls.
We have $v_p(R)=0$. If $v_q(R)\geq b_nR^Q/2$, take $r=R$ and
choose $x$ along the curve so that $v_x(R)=b_nR^Q/2$.
Otherwise take $x=q$. Since $q$ is an interior point,
$v_x(s)=b_ns^Q$ for all sufficiently small $s>0$. Hence
\[
  v_x(s)-\frac{b_n}{2}\left(\frac{s^2}{R}\right)^Q
\]
is positive for small $s>0$ and negative at $s=R$. Let $r$ be its
largest zero in $(0,R)$. In either case,
\[
  v_x(s)\leq\frac{b_n}{2}\left(\frac{s^2}{R}\right)^Q
  \qquad (r<s\leq R).
\]
If $2r\leq R$, taking $s=2r$ gives $v_x(2r)\leq 2^{2Q}v_x(r)$.
If $2r>R$, the volume of the whole ball gives
\[
  v_x(2r)\leq b_n(2r)^Q
  =2^{Q+1}\left(\frac{R}{r}\right)^Q v_x(r)
  \leq 2^{2Q+1}v_x(r).
\]
This proves \eqref{eq:hs-volume-choice}.

For this choice of $x$ and $r$, we have
$0<v_x(r)\leq b_n r^Q/2$ since $r\leq R$.
Taking $\varphi=\varphi_{x,r}$ in \eqref{eq:hs-volume-quotient} and
using \eqref{eq:hs-volume-choice}, we obtain
\[
  \mathcal R_\Omega(\varphi)
  \leq C_n\,\frac{v_x(r)^{1/Q}}{r^2}
  \leq \frac{C_n}{R}.
  \qedhere
\]
\end{proof}

\begin{proof}[Proof of Theorem \ref{thm:isometric upper bound}]
For $R>0$ consider the exterior layer
\[
  L_R=\{p\in\mathbb H^n:R\leq d_{CC}(p,\Omega)\leq 2R\}.
\]
We first estimate how many disjoint balls of radius $5R$ can be
centered in $L_R$. Define
\[
  \eta_R(p)=\min\left\{1,\left(2-\frac{d_{CC}(p,\Omega)}{R}\right)_+
                       \right\},
  \qquad t_+=\max\{t,0\}.
\]
The function $\eta_R$ has compact support, equals $1$ on $\Omega$
and is $1/R$-Lipschitz with respect to $d_{CC}$. Restricting it to
the integral curves of the horizontal vector fields $X_j,Y_j$
gives the weak gradient bound
\[
  |\nabla^H\eta_R|_H\leq \frac{C_n}{R}\,\mathbf 1_{L_R}
  \qquad\text{almost everywhere}.
\]
By the horizontal $L^1$ Sobolev inequality of
Capogna, Danielli, and Garofalo
\cite[Theorem~1.1]{CDG1994}, together with the
homogeneity of $\mathbb H^n$, we obtain, by smooth
approximation of $\eta_R$,
\begin{equation}\label{eq:hs-volume-layer}
  |\Omega|^{(Q-1)/Q}
  \leq \|\eta_R\|_{L^{Q/(Q-1)}(\mathbb H^n)}
  \leq C_n\int_{\mathbb H^n}|\nabla^H\eta_R|_H\,dV
  \leq \frac{C_n}{R}|L_R|.
\end{equation}

Choose a maximal $12R$-separated set $\{p_1,\ldots,p_N\}$ in the
compact set $L_R$. The balls $B_{CC}(p_i,12R)$ cover $L_R$, while
the balls $B_{CC}(p_i,5R)$ are pairwise disjoint. Consequently,
\[
  |L_R|\leq N b_n(12R)^Q,
  \qquad
  N\geq c_n\,\frac{|\Omega|^{(Q-1)/Q}}{R^{Q-1}}
\]
by \eqref{eq:hs-volume-layer}. Given $k\geq1$, choose
\[
  R=\alpha_n\,\frac{|\Omega|^{1/Q}}{(k+1)^{1/(Q-1)}},
\]
where $\alpha_n>0$ is small enough that $c_n\alpha_n^{1-Q}\geq1$.
Then $N\geq k+1$.

Apply Lemma~\ref{lem:hs-volume-cutoff} at $p_1,\ldots,p_{k+1}$
and denote the resulting functions by $\varphi_1,\ldots,\varphi_{k+1}$.
Their traces are nonzero and have pairwise disjoint supports. Thus
\[
  E=\operatorname{span}\{\varphi_1,\ldots,\varphi_{k+1}\}\subset V
  \quad\text{satisfies}\quad
  \dim E=k+1,\qquad E\cap\ker T=\{0\}.
\]
Hence for $0\ne u=\sum_{i=1}^{k+1}t_i\varphi_i\in E$,
\[
  \mathcal R_\Omega(u)
  =\frac{\sum_{i=1}^{k+1}t_i^2 a(\varphi_i,\varphi_i)}
         {\sum_{i=1}^{k+1}t_i^2\|T\varphi_i\|_B^2}
  \leq\max_{1\leq i\leq k+1}\mathcal R_\Omega(\varphi_i)
  \leq\frac{C_n}{R}.
\]
The min--max characterization and $k+1\leq 2k$ now yield $(\ref{eq:isometric upper bound})$.

Next we prove the optimality of the exponent. Fix $\Omega$, recall that in the proof of compactness of
the trace operator in Section~2, for each sufficiently small
$r>0$, we constructed a Borel partition
\[
  S=E_1\cup\cdots\cup E_M
\]
such that
\[
  \operatorname{diam} E_i\leq 2r,
  \qquad
  \mu(E_i)\geq c'r^{Q-1},
  \qquad 1\leq i\leq M,
\]
where $c'>0$ is independent of $r$. Since the sets $E_i$
are pairwise disjoint, we have
\[
  \mu(S)=\sum_{i=1}^M\mu(E_i)
  \geq Mc'r^{Q-1}.
\]
It follows that
\[
  M\leq \frac{\mu(S)}{c'r^{Q-1}}.
\]

Recall also that the boundary averaging operator
$P_r:B\to B$ is defined by
\[
  (P_rf)|_{E_i}=f_{E_i}
  :=\frac{1}{\mu(E_i)}\int_{E_i}f\,d\mu,
  \qquad 1\leq i\leq M.
\]
In particular, for every $u\in V$, we have
\[
  P_rTu
  =\sum_{i=1}^M
  \left(\frac{1}{\mu(E_i)}
  \int_{E_i}Tu\,d\mu\right)\mathbf{1}_{E_i}.
\]
Consequently,
\[
  \operatorname{Ran}(P_rT)
  \subseteq \operatorname{Ran}(P_r)
  \subseteq \operatorname{span}
  \{\mathbf{1}_{E_1},\ldots,\mathbf{1}_{E_M}\},
\]
and hence
\[
  \operatorname{rank}(P_rT)
  \leq M
  \leq \frac{\mu(S)}{c'r^{Q-1}}.
\]

Setting $A_\Omega=\mu(S)/c'$ and recalling the
approximation estimate \eqref{eq:1} established in
Section~2, we obtain
\begin{equation}\label{eq:hs-volume-rank}
  \operatorname{rank}(P_rT)\leq A_\Omega r^{-(Q-1)},
  \qquad
  \|Tu-P_rTu\|_B^2
  \leq D_\Omega r\|u\|_V^2
  \quad (u\in V),
\end{equation}
for all sufficiently small $r>0$, where
$A_\Omega,D_\Omega>0$ are independent of $r$.

Furthermore, by the norm equivalence established in
Section~2 on the closed subspace
\[
  V_0=\left\{u\in V:\int_S Tu\,d\mu=0\right\},
\]
there exists a constant $C_\Omega>0$ such that
\[
  \|u\|_V^2\leq C_\Omega a(u,u)
  \qquad (u\in V_0).
\]
Combining this inequality with
\eqref{eq:hs-volume-rank}, we deduce that
\begin{equation}\label{eq:hs-volume-energy}
  \|Tu-P_rTu\|_B^2
  \leq C_\Omega r\,a(u,u)
  \qquad (u\in V_0),
\end{equation}
where, here and below, $C_\Omega$ denotes a positive
constant depending only on $\Omega$ and may vary
from line to line.

Let $u_0,u_1,\ldots$ be real horizontal Steklov eigenfunctions
corresponding to $\sigma_0^H(\Omega),\sigma_1^H(\Omega),\ldots$,
chosen so that their traces $\psi_j=Tu_j$ form an orthonormal
basis of $B$, with $\psi_0=\mu(S)^{-1/2}$.
For each integer $k\geq1$, set
\[
  F_k=\operatorname{span}\{u_1,\ldots,u_k\}.
\]
Since the traces $\psi_1,\ldots,\psi_k$ are orthonormal,
the functions $u_1,\ldots,u_k$ are linearly independent,
and hence $\dim F_k=k$.
Moreover, for every $1\leq j\leq k$, we have
\[
  \int_S Tu_j\,d\mu
  =\mu(S)^{1/2}\int_S\psi_j\psi_0\,d\mu
  =0.
\]
Consequently, $F_k\subset V_0$.

By the weak eigenvalue equations and the orthonormality
of the traces, we obtain
\[
  a(u_i,u_j)
  =\sigma_i^H(\Omega)\int_S\psi_i\psi_j\,d\mu
  =\sigma_i^H(\Omega)\delta_{ij}.
\]
Thus, for every $u=\sum_{j=1}^k t_j u_j\in F_k$, we have
\[
  \|Tu\|_B^2
  =\left\|\sum_{j=1}^k t_j\psi_j\right\|_B^2
  =\sum_{j=1}^k t_j^2
\]
and
\begin{equation}\label{eq:hs-volume-spectral-energy}
\begin{aligned}
  a(u,u)
  &=\sum_{i,j=1}^k t_it_j a(u_i,u_j)\\
  &=\sum_{j=1}^k\sigma_j^H(\Omega)t_j^2\\
  &\leq \sigma_k^H(\Omega)\sum_{j=1}^k t_j^2\\
  &=\sigma_k^H(\Omega)\|Tu\|_B^2.
\end{aligned}
\end{equation}

Let $r_*>0$ be such that \eqref{eq:hs-volume-rank}
and \eqref{eq:hs-volume-energy} hold for every
$0<r<r_*$. Choose an integer $k_0\geq2$ sufficiently
large so that
\[
  \left(\frac{2A_\Omega}{k_0}\right)^{1/(Q-1)}
  <r_*.
\]
For each $k\geq k_0$, take
\[
  r=\left(\frac{2A_\Omega}{k}\right)^{1/(Q-1)}.
\]
Then $0<r<r_*$, and \eqref{eq:hs-volume-rank} implies
\[
  \operatorname{rank}\bigl((P_rT)|_{F_k}\bigr)
  \leq\operatorname{rank}(P_rT)
  \leq A_\Omega r^{-(Q-1)}
  =\frac{k}{2}
  <\dim F_k.
\]
It follows from the rank--nullity theorem that
\[
  \dim\ker\bigl((P_rT)|_{F_k}\bigr)
  \geq k-\frac{k}{2}>0.
\]
Hence there exists a nonzero function $u\in F_k$
such that $P_rTu=0$.

Since the traces $\psi_1,\ldots,\psi_k$ are orthonormal,
we have $\|Tu\|_B^2>0$.
Recalling that $F_k\subset V_0$ and combining
\eqref{eq:hs-volume-energy} with
\eqref{eq:hs-volume-spectral-energy}, we obtain
\[
\begin{aligned}
  \|Tu\|_B^2
  &=\|Tu-P_rTu\|_B^2\\
  &\leq C_\Omega r\,a(u,u)\\
  &\leq C_\Omega r\,\sigma_k^H(\Omega)\|Tu\|_B^2.
\end{aligned}
\]
Dividing both sides by $\|Tu\|_B^2$ and substituting
the chosen value of $r$, we deduce that
\[
  \sigma_k^H(\Omega)
  \geq\frac{1}{C_\Omega r}
  =\frac{1}{C_\Omega}
  \left(\frac{k}{2A_\Omega}\right)^{1/(Q-1)}
  =c_\Omega' k^{1/(Q-1)}
\]
for every $k\geq k_0$, where
\[
  c_\Omega'
  =\frac{1}{C_\Omega(2A_\Omega)^{1/(Q-1)}}>0.
\]

It remains to extend this estimate to the finitely many
indices $1\leq k<k_0$. Since $\Omega$ is connected,
we have $\sigma_1^H(\Omega)>0$. By the monotonicity
of the eigenvalues, for every $1\leq k<k_0$,
\[
  \sigma_k^H(\Omega)
  \geq\sigma_1^H(\Omega)
  \geq\frac{\sigma_1^H(\Omega)}{k_0^{1/(Q-1)}}
  k^{1/(Q-1)}.
\]
Therefore, setting
\[
  c_\Omega
  =\min\left\{
    c_\Omega',
    \frac{\sigma_1^H(\Omega)}{k_0^{1/(Q-1)}}
  \right\}>0,
\]
we conclude that
\[
  \sigma_k^H(\Omega)\geq c_\Omega k^{1/(Q-1)}
  \qquad\text{for every integer }k\geq1.
\]
This proves \eqref{eq:horizontal-steklov-growth}
and establishes the optimality of the exponent
$1/(Q-1)$ in \eqref{eq:isometric upper bound}.
\end{proof}

\paragraph{Acknowledgements}
   The first author is supported by the Natural Science Foundation of China (Grant No. 12671074, 12531002, 12271039).
\paragraph{AI assistance statement}
During the preparation of this work, the authors used ChatGPT 6.2 to assist with mathematical exploration, review the logical structure of the proof, and polish the language. After using this tool, the authors reviewed and edited the content as needed and take full responsibility for the content of this publication.

\end{document}